\documentclass[10pt]{amsart}

\usepackage[english]{babel}
\usepackage[a4paper,top=2cm,bottom=2cm,left=3cm,right=3cm,marginparwidth=1.75cm]{geometry}

\usepackage{amsmath}
\usepackage{graphicx}
\usepackage[colorlinks=true, allcolors=blue]{hyperref}
\usepackage{comment}
\usepackage{amsmath,amsthm,amssymb,amsfonts,amscd, amsbsy,mathtools}
\usepackage{float}
\usepackage{booktabs}
\usepackage{makecell}
\usepackage{multirow}
\usepackage{booktabs}
\usepackage{array}
\usepackage{tabularx}
\usepackage{tikz-cd}
\usepackage{stackengine,scalerel}
\usepackage{mathrsfs} 
\usepackage{chngcntr}

\usepackage[table]{xcolor}

\definecolor{tablehead}{gray}{0.90}
\definecolor{rowgray}{gray}{0.96}

\counterwithin{table}{section}

\newtheorem{lemma}{Lemma}[section]
\newtheorem{theorem}{Theorem}[section]
\newtheorem{proposition}{Proposition}[section]

\newtheorem{remark}{Remark}[section]

\newtheorem{example*}{Example}
\newtheorem{remark*}{Remark}
\newtheorem{lemma*}{Lemma}
\newtheorem{theorem*}{Theorem}
\newtheorem{proposition*}{Proposition}
\newtheorem{corollary*}{Corollary}
\newtheorem{definition*}{Definition}

\newcommand{\R}{\ensuremath{\mathbb{R}}}
\renewcommand{\S}{\ensuremath{\mathbb{S}}}
\renewcommand{\H}{\ensuremath{\mathbb{H}}}
\newcommand{\g}[1]{\ensuremath{\mathfrak{#1}}}

\DeclareMathOperator{\Isom}{Isom}

\DeclareMathOperator{\ad}{ad}

\DeclareMathOperator{\tr}{tr}

\newcommand{\co}{\colon}
\newcommand{\pl}{\langle}
\newcommand{\pr}{\rangle}

\begin{document}

\title{Surfaces with Constant Principal Curvatures in Three-Dimensional Metric Lie Groups}

\author{Ferreira, T. A., Manfio, F., dos Santos, J.P.}

\address{Fernando Manfio - Instituto de Ciências Matemáticas e de Computação (ICMC) - Universidade de São Paulo, 13566-590, São Carlos - SP , Brazil}
\email{manfio@icmc.usp.br}
\address{João Paulo dos Santos - Departamento de Matemática - Universidade de Brasília, 13566-590, Brasília - DF , Brazil}
\email{j.p.santos@unb.br}
\address{Tarcios Andrey Ferreira - Instituto de Ciências Matemáticas e de Computação (ICMC) - Universidade de São Paulo, 13566-590, São Carlos - SP , Brazil}
\email{t.a.ferreira@icmc.usp.br}



\begin{abstract}
In this paper, we classify surfaces with constant principal curvatures in tridimensional metric Lie groups, which can be distinguished between being unimodular and non-uni\-mo\-du\-lar, showing that these surfaces are precisely the homogeneous surfaces. Moreover, in the unimodular case, such surfaces are always minimal, while in the non-unimodular case there are non-minimal examples.
\end{abstract}

\maketitle

\section{Introduction}

It is a classical result of Cartan, from the 1930s, that isoparametric hypersurfaces in space forms are precisely those with constant principal curvatures. He also obtained their complete classification in the hyperbolic spaces $\mathbb{H}^n$. Shortly thereafter, Segre established the corresponding result for Euclidean spaces $\mathbb{R}^n$ (see \cite{Cartan38, Cartan39, LeviCivita, Segre, Somigliana}). In both settings, isoparametric hypersurfaces coincide locally with extrinsically homogeneous hypersurfaces, that is, codimension-one orbits of isometric group actions on the ambient space. The spherical case, however, is substantially more subtle. Unlike Euclidean and hyperbolic spaces, spheres admit inhomogeneous isoparametric hypersurfaces, making their classification considerably more involved (see \cite{CecilChi, SChiII, SChiIII, Immervoll, Miyaoka, MiyaokaErrata}).

More generally, if the ambient manifold is homogeneous, every homogeneous hypersurface is isoparametric and has constant principal curvatures. The converse, however, does not hold in general: neither the isoparametric condition nor the constancy of the principal curvatures implies homogeneity. Furthermore, outside the constant-curvature setting, these two notions are, in general, independent.

Simply connected homogeneous $3$-manifolds are classified according to the dimension of their isometry group, which can be $3$, $4$, or $6$. The case of dimension $6$ corresponds exactly to the space forms, namely, the simply connected complete Riemannian manifolds of constant sectional curvature. When the isometry group has dimension $4$, one obtains the family of $\mathbb{E}(\kappa,\tau)$ spaces. These are the total spaces of Riemannian submersions with bundle curvature $\tau$ over the simply connected complete surface $M^2(\kappa)$ of constant curvature $\kappa$. If $\tau=0$, the spaces reduce to the Riemannian products $\mathbb{H}^2(\kappa)\times\mathbb{R}$ and $\mathbb{S}^2(\kappa)\times\mathbb{R}$. When $\tau\neq0$, there are three possibilities according to the sign of $\kappa$: the Heisenberg group $\mathrm{Nil}_3$ if $\kappa=0$, the Berger spheres if $\kappa>0$, and the universal cover of $\mathrm{SL}_2(\mathbb{R})$ endowed with a left-invariant metric if $\kappa<0$. In all these spaces, the notions of isoparametric surfaces (and thus homogeneity) and surfaces with constant principal curvatures are equivalent \cite{MiguelManzano}.

The case in which the isometry group has dimension $3$ is considerably less understood. These manifolds are the tridimensional Lie groups endowed with left-invariant metrics, excluding the space forms and the $\mathbb{E}(\kappa,\tau)$ spaces, where the close relationship between constant principal curvatures and homogeneity motivates the present work. Moreover, the recent classification of homogeneous surfaces in homogeneous $3$-manifolds obtained in \cite{MiguelTarciosTomas} provides an essential foundation for our approach.

The study of homogeneous hypersurfaces has also attracted considerable attention in homogeneous manifolds of dimension four. Most existing works focus on the classification of isoparametric hypersurfaces, which consequently yields a classification of homogeneous hypersurfaces. For instance, the cases of $\mathbb{S}^3\times\mathbb{R}$ and $\mathbb{H}^3\times\mathbb{R}$ were investigated in \cite{ManfioSantosVanderSantos}. The classification in the complex space forms $\mathbb{C}\mathbf{P}^2$ and $\mathbb{C}\mathbf{H}^2$ was obtained in \cite{DIAZRAMOSComplexhyper,MiguelComplexPro}. For the product spaces $\mathbb{S}^2\times\mathbb{R}^2$, $\mathbb{H}^2\times\mathbb{S}^2$, $\mathbb{H}^2\times\mathbb{R}^2$, $\mathbb{S}^2\times\mathbb{S}^2$, and $\mathbb{H}^2\times\mathbb{H}^2$, we refer the reader to \cite{joaojoao,Urbano,GaoMaYao}. More recently, in \cite{dhaeneGuoxin} the authors classified hypersurfaces with constant principal curvatures in $\mathrm{Sol}_0^4$ and, as a consequence, obtained the classification of homogeneous hypersurfaces in that space. For further results on homogeneous hypersurfaces in four-dimensional homogeneous manifolds, we also refer the reader to \cite{FerreiraHomogen}.

Tridimensional Riemannian homogeneous spaces whose isometry groups have dimension three can be classified into unimodular and non-unimodular metric Lie groups. This classification is determined by the structure of the corresponding Lie algebras. More precisely, in the unimodular case, the classification can be entirely characterized by constants, $\lambda_1$, $\lambda_2$, and $\lambda_3$, whereas in the non-unimodular case, it is determined by constants $\alpha$ and $\beta$. These constants uniquely determine the corresponding homogeneous space and its Riemannian metric. Furthermore, in these spaces, the unit normal vector field along an isometric immersion can be expressed in terms of smooth functions, $\nu_1$, $\nu_2$, and $\nu_3$, which are the components of the unit normal with respect to an orthonormal frame $\{E_1,E_2,E_3\}$ associated with the metric and induced by an basis of the corresponding Lie algebra. 

\vspace{.2cm}

We can now state the main result of this work:

\begin{theorem*}\label{main_theorem}
Let $G$ be a tridimensional Riemannian homogeneous space, that is, a space form, an $\mathbb{E}(\kappa,\tau)$-space, or a tridimensional metric Lie group (unimodular or non-unimodular). Then a regular surface $\Sigma \subset G$ has constant principal curvatures if and only if it is homogeneous. 
\end{theorem*}

Theorem \ref{main_theorem} follows from the results on isoparametric surfaces in space forms, the classification of the corresponding surfaces in the $\mathbb{E}(\kappa,\tau)$-spaces obtained in \cite{MiguelManzano}, and the following result, which will be proved in this paper.

\begin{theorem*}\label{main_theorem_2}
Let $G$ be a tridimensional metric Lie group and $\Sigma\subset G$ be a regular surface.
\begin{enumerate}
\item If $G$ is unimodular with structure constants $\lambda_1\geq \lambda_2 \geq \lambda_3$. If $\lambda_1 = \lambda_2 = \lambda_3 $ or $\lambda_1 = \lambda_2 \ne \lambda_3 =0 $ then $G$ has constant sectional curvature and is isometric to $\S^3$ or $\R^3$ (that is $ \mu_1 = 0 $ or $\mu_3 = 0$). Otherwise, the following assertions are equivalent: 
\begin{enumerate}
            \item $\Sigma$ has constant principal curvatures;
            \item $\Sigma$ has constant angle functions;
            \item $\Sigma$ is homogeneous;
            \item $\Sigma$ is minimal.
\end{enumerate}
\item If $G$ is non-unimodular and not of constant sectional curvature, then the following assertions are equivalent:
        \begin{enumerate}
            \item $\Sigma$ has constant principal curvatures.
            \item $\Sigma$ has constant angle functions.
            \item $\Sigma$ is homogeneous.
        \end{enumerate}
    \end{enumerate}
\end{theorem*}

The paper is organized as follows. In Section~\ref{sec_prelimiary}, we describe the structure of metric Lie groups and derive the fundamental equations that will be used throughout the paper. We also introduce the \emph{angle functions}, namely the smooth functions that determine the unit normal vector field of a surface with respect to a fixed orthonormal frame. Next, in Section~\ref{sec_unimod_nonunimod}, we present the classes of unimodular and non-unimodular metric Lie groups. In Section~\ref{sec_consnt_angle_equiv_const_princ_curvat}, we show that a surface with constant principal curvatures has constant angle functions. Finally, in Section~\ref{section_constantangle_homogenous}, we prove that a surface with constant angle functions is homogeneous. 

\section{Preliminaries }\label{sec_prelimiary}

Let $G$ be a tridimensional metric Lie group endowed with an orthonormal frame $\{E_1,E_2, E_3\}$. Given a regular surface $\Sigma$ of $G$, let $\{e_1,e_2\}$ be a local orthonormal frame of principal directions along $\Sigma$, and let $\eta_1,\eta_2$ be the principal curvature associated to $\{e_1,e_2\}$. We set
\begin{equation}\label{eq_def_ort_basis_princ_direc}
    e_1 = \sum_{j=1}^3 a_{j} E_j \quad\text{and} \quad e_2 = \sum_{j=1}^3 b_{j} E_j, 
\end{equation}
where $a_i\co\Sigma \to \mathbb{R}$ and $b_j\co\Sigma\to\mathbb{R}$ are smooth functions. If $N$ denote a unit normal vector field along $\Sigma$, we can write 
$$ N = \nu_1 E_1 + \nu_2  E_2 + \nu_3 E_3,$$
for some smooth functions $\nu_i\co \Sigma\to\mathbb{R}$, that will be called the {\em angle functions}.

Let $\nabla$ and $\overline{\nabla}$ be the Riemannian connections of $\Sigma$ and $G$, respectively. Since $\langle e_i,e_j \rangle = \delta_{ij} $, then $e_k \langle e_i ,  e_j \rangle = 0 $, for $i,j,k=1,2$. Thus, one has
$$ \overline{\nabla}_{e_1} e_1 = \Psi_1 e_2 + \eta_1 N , \quad
\overline{\nabla}_{e_1} e_2 =  - \Psi_1 e_1, \quad
\overline{\nabla}_{e_2} e_1 = \Psi_2 e_2, \quad
\overline{\nabla}_{e_2} e_2 = -\Psi_2 e_1 + \eta_2 N, $$
for some smooth functions $\Psi_1\co\Sigma\to\R$ and $\Psi_2\co\Sigma\to\R$ along $\Sigma$.

Here and in the sequel, $\alpha$ stands for the second fundamental form of $\Sigma$ given by
$$ \pl\alpha(X,Y),N\pr = \pl SX,Y\pr,$$
for all $X,Y\in\mathfrak{X}(\Sigma)$, where $S$ denotes the shape operator of $\Sigma$ with respect to $N$. Since the codimension of $\Sigma$ is equal to $1$, then 
$$
(\overline{\nabla}_X \alpha) (Y,Z,N) = X\langle \alpha(Y,Z),N \rangle - \langle \alpha(\nabla_X Y, Z) , N \rangle - \langle \alpha(Y,\nabla_X Z), N \rangle. 
$$
In the case of the principal curvatures are constant, and since $\alpha(e_i,e_j)=\delta_{ij}\eta_i N$, one has 
$$ \begin{aligned}
     (\overline{\nabla}_{e_1} \alpha) (e_2,e_1,N) & = \Psi_1 (\eta_1 - \eta_2), & 
     (\overline{\nabla}_{e_1} \alpha) (e_2,e_2,N) & = 0, \\
    (\overline{\nabla}_{e_2} \alpha) (e_1,e_1,N) & = 0, & 
    (\overline{\nabla}_{e_2} \alpha) (e_1,e_2,N) & =  \Psi_2 (\eta_1 - \eta_2) .
\end{aligned}$$
Thus, the Codazzi equation reads
\begin{equation}\label{Codazzi_equation}
\langle \overline{R}(e_1,e_2) e_1 , N \rangle = \Psi_1 (\eta_1 - \eta_2)
\quad\text{and}\quad
\langle \overline{R}(e_1,e_2) e_2 , N \rangle = \Psi_2 (\eta_1 - \eta_2).
\end{equation}

\section{Tridimensional metric Lie groups} \label{sec_unimod_nonunimod}

In the theory of $3$-dimensional metric Lie groups, there are two important classes of objects that we will review here. Let $G$ be a Lie group and $\g{g}$ its Lie algebra. Consider the adjoint transformation $\ad_X\co\g{g} \to \g{g}$, $ \ad_X Y \mapsto [X,Y] $. A Lie algebra $\g{g}$ that satisfies $\tr(\ad_X)=0$ for all $X\in \g{g}$ is called {\em unimodular}, and in this case $G$ is called an {\em unimodular metric Lie group}. Otherwise, it is called {\em non-unimodular}.

\subsection{Unimodular metric Lie groups}

Let $G$ be a connected $3$-dimensional Lie group with left invariant metric $\langle\cdot,\cdot\rangle$. Choosing an orientation for the Lie algebra $\mathfrak{g}$ of $G$, we
have a well defined cross product $\times$ on $\mathfrak{g}$. The following result (cf. \cite[Lemma 4.1]{Milnor}) provides a formula for the Lie algebra operation.

\begin{proposition}
The bracket product operation in this Lie algebra $\mathfrak{g}$ is related to the cross product operation by the formula 
\[
L( X \times Y) = [X,Y],
\]
for all $X,Y\in\mathfrak{g}$, where $L$ is a uniquely defined linear mapping from $\mathfrak{g}$ to itself. Moreover, the Lie group $G$ is unimodular if and only if $L$ is self adjoint. 
\end{proposition}

Therefore, there exists an orthonormal basis $\{E_1,E_2,E_3\}$ of $\g{g}$ such that
\begin{equation}\label{unimodular brackets}
	[E_1,E_2]=\lambda_3 E_3,\qquad [E_2,E_3]=\lambda_1 E_1,\qquad [E_3,E_1]=\lambda_2 E_2,
\end{equation}
for some constants $\lambda_1,\lambda_2,\lambda_3 \in \mathbb{R}$. These constants determine the geometry and group structure of the unique simply connected metric Lie group $G$ with Lie algebra $\g{g}$ and left invariant metric $\langle\cdot,\cdot\rangle$.

\vspace{.2cm}

Note that changing the sign of all the $\lambda_i$ corresponds to a change in the orientation in $\g{g}$, but the metric structure does not change. Also, if one multiplies all the $\lambda_i$ by a positive number, it corresponds to rescaling the metric in $G$, but again, the underlying group structure remains the same.
From now on, we will assume without loss of generality that $\lambda_1\geq\lambda_2\geq\lambda_3$ and at most one $\lambda_i<0$.
A list of the corresponding Lie groups is given in Table \ref{tab:unimgroups}.
\renewcommand{\arraystretch}{1.4}
\arrayrulecolor{gray!80}
\begin{table}[ht]
	\centering
	\begin{tabular}{| >{\columncolor{gray!10}}l | >{\footnotesize}c | >{\footnotesize}c | >{\footnotesize}c | >{\footnotesize}c | >{\footnotesize}c | >{\footnotesize}c |}
		\hline
		\rowcolor{gray!25} 
		{\normalsize Lie group} & {\normalsize $\mathsf{SU}_2$} & {\normalsize $\widetilde{\mathsf{E}}_2$} & {\normalsize $\widetilde{\mathsf{SL}}_2(\R)$} & {\normalsize $\mathsf{Sol}_3$} & {\normalsize $\mathsf{Nil}_3$} & {\normalsize $\R^3$} \\ 
		\hline
		\makecell[l]{Signs of \\ $\lambda_1,\lambda_2,\lambda_3$} & $+ \ + \ +$ & $+ \ + \ 0$ & $+ \ + \ -$ & $+ \ 0 \ -$ & $+ \ 0 \ 0$ & $0 \ 0 \ 0$ \\
		\hline
	\end{tabular}
	\bigskip
	\caption{Three-dimensional simply-connected unimodular Lie groups in terms of the structure constants.}
	\label{tab:unimgroups}
\end{table}

\begin{remark} \label{remark isometry group unimodular} 

Regarding the constants $\lambda_i$, we have:
\begin{enumerate} 
    \item If $\lambda_1 \neq 0$ and $\lambda_2 = \lambda_3 \ne \lambda_1$, then $(G,\langle\cdot,\cdot\rangle)$ is isometric to $\mathbb{E}\left(\lambda_1\lambda_3,\frac{\lambda_1}{2}\right)$, and $\Isom(G)$ has dimension $4$.

    \item If $\lambda_1=\lambda_2\neq\lambda_3=0$ then $G$ is isomorphic to the universal cover $\widetilde{\mathsf{E}}_2$ of the Euclidean group of the plane (which is isometric to the Euclidean space $\R^3$). 
    
    \item If $\lambda_1=\lambda_2=\lambda_3$, then $G$ is isomorphic to $\R^3$ or $\mathsf{SU}_2$, it has non-negative constant sectional curvature and $6$-dimensional isometry group.
    
    \item When all $\lambda_i$ are distinct, then $\Isom(G)$ has dimension $3$.
\end{enumerate} 
\end{remark}

A description of the full isometry group of each unimodular group $G$ can be found in \cite{HaLee}, while a full description of this groups and their left invariant metrics can be found in \cite{Meeks}. Consider now the real numbers $\mu_1$, $\mu_2$ and $\mu_3$ given by 
$$
\mu_1 =\frac{1}{2}( - \lambda_1 + \lambda_2 +\lambda_3), \quad 
\mu_2 = \frac{1}{2}(\lambda_1 - \lambda_2 + \lambda_3),
\quad\text{and}\quad
\mu_3 =\frac{1}{2}(\lambda_1 + \lambda_2 - \lambda_3). 
$$

\begin{remark}\label{remark_muis}
The assumption that $\lambda_1 \geq \lambda_2 \geq \lambda_3$, together with the condition that only $\lambda_3$ is negative, implies that $G = \mathbb{R}^3$, unless $\lambda_1 = \lambda_2 = \lambda_3 = 0$. Thus, 
    \begin{enumerate}
        \item $\mu_1$ vanishes if and only if $ \lambda_1 =  \lambda_2 + \lambda_3$ which implies that $ \lambda_3 \geq 0 $.
        \item $\mu_2$ vanishes if and only if $ \lambda_2 =  \lambda_1 + \lambda_3$ which implies that $ \lambda_3 \leq 0 $.
        \item  $\mu_3$ vanishes if and only if $ \lambda_1 + \lambda_2 = \lambda_3$ which is a contradiction since $\lambda_1, \lambda_2 \geq 0 $.
    \end{enumerate}
Thus, it follows from Remark \ref{remark isometry group unimodular} that:
\begin{enumerate}

\item[(i)] $\mu_1 = 0 $ if and only if $G = \textnormal{SU}_2$ ($\lambda_i > 0$ for all $i$) or $G = \Tilde{E}_2$ which, in this case, is isometric to $\R^3$ ($\lambda_1 = \lambda_2 \ne \lambda_3 = 0 $).

\item[(ii)] $\mu_2 = 0 $ if and only if $G = \Tilde{E}_2$, again isometric to $\R^3$ ($\lambda_1 = \lambda_2 \ne \lambda_3 = 0 $), $G = \widetilde{\textnormal{SL}}_2(\R)$ ($\lambda_1, \lambda_2 > 0$ and $\lambda_3 < 0$) or $G = \textnormal{Sol}_3$ ($\lambda_2 = 0$ and $\lambda_3 = - \lambda_1$).
\end{enumerate}
\end{remark}

Hence, through this work we will suppose that $\mu_1 \ne 0$ and $\mu_3 \ne 0$. Using the Koszul formula, we obtain  
\begin{equation}\label{unimodular connection}
	\begin{aligned}
	    \overline{\nabla}_{E_1}E_1 & = 0 , & \overline{\nabla}_{E_1}E_2 & = \mu_1 E_3 , & \overline{\nabla}_{E_1}E_3 & = -\mu_1 E_2 , \\
		\overline{\nabla}_{E_2}E_1 & = -\mu_2 E_3 , & \overline{\nabla}_{E_2}E_2 & = 0 , & \overline{\nabla}_{E_2}E_3 & = \mu_2 E_1 , \\
		\overline{\nabla}_{E_3}E_1 & = \mu_3 E_2 , & \overline{\nabla}_{E_3}E_2 & = -\mu_3 E_1 , & \overline{\nabla}_{E_3}E_3 & = 0 . 
	\end{aligned}
\end{equation}
Moreover, following \cite{Manzano}, the Riemannian curvature tensor $R$ of $G$ reads
\begin{equation}\label{eq_R_unimod}
R  = (\mu_2\mu_3 - \lambda_1\mu_1)R_1 + (\mu_1\mu_3 - \lambda_2\mu_2) R_2 + (\mu_1\mu_2 - \lambda_3\mu_3) R_3, 
\end{equation}
where the tensor $R_i$ is given by  
\begin{eqnarray}\label{eq_Ri}
    \begin{aligned}
        R_i(X,Y)Z = & \langle X , Z \rangle Y - \langle Y , Z \rangle X - \langle Z , E_i \rangle \langle X , E_i \rangle Y \\ 
        & + \langle Z,E_i\rangle\langle Y,E_i\rangle X-\langle Y,E_i\rangle\langle X,Z\rangle E_i+\langle X,E_i\rangle\langle Y,Z\rangle E_i.
    \end{aligned}
\end{eqnarray}

Let now $\{ e_1, e_2 \}$ be a positively oriented orthonormal frame of $\Sigma$, not necessarily of principal directions. This frame can be completed to a positively oriented orthonormal frame $\{ e_1, e_2, N \}$. The tangent projections of the standard left-invariant
vector fields and their angle functions are defined by
\[
T_i = E^{\top}_i = E_i - \nu_i N,
\]
for $1\leq i\leq3$. Hence, they must satisfy the relations
$$ \sum^3_{i=1} \nu_i T_i =0 \quad\text{and}\quad
\langle T_i, T_j \rangle = \delta_{ji} - \nu_i \nu_j, \quad \textnormal{ for } 1\leq i,j\leq3 $$
Following \cite{CastroManzanoSantiago}, we have
\[
\langle \overline{R}_i(e_1, e_2) e_2, e_1\rangle=-\nu_i^2,
\]
and the Gauss equation for this immersion is given by
$$ \langle R(e_1, e_2) e_2, e_1\rangle = \langle \overline{R}(e_1, e_2) e_2, e_1\rangle + \det(S)
=  \det(S) - (C_1 \nu^2_1 + C_2 \nu^2_2 + C_3 \nu_3^2),$$
where
\[
C_1 = \mu_2 \mu_3 - \lambda _1 \mu_1, \quad 
C_2 = \mu_1 \mu_3 - \lambda_2 \mu_2,
\quad\text{and}\quad
C_3 = \mu_1 \mu_2 - \lambda_3 \mu_3.
\]

The following proposition, which can be found in \cite[Proposition 3.1]{CastroManzanoSantiago}, gives the structure equations of a surface in a one-dimensional Lie group.

\begin{proposition}\label{prop:3.2}
Let $\Sigma$ be an orientable Riemannian surface isometrically immersed in an unimodular metric Lie group $G$. Hence, the tuple $(S, J, T_1, T_2, T_3, \nu_1, \nu_2, \nu_3)$ satisfies the following conditions:
\begin{enumerate}
    \item[(i)]   Algebraic relations: 
    $$\langle T_i , T_j \rangle =  \delta_{ji} - \nu_i \nu_j, \quad  \textnormal{for all} \quad i, j \in \{ 1, 2, 3 \}.$$
    \item[(ii)] Gauss equation: 
    $$ \langle R(e_1, e_2) e_2, e_1\rangle = \det(S) - (C_1 \nu_1^2 + C_2 \nu_2^2 + C_3 \nu_3^2).$$
    
    \item[(iii)] Codazzi equation:
    \begin{equation}\label{Codazzi_equation_CMS}
        \nabla_X S Y - \nabla_Y S X - S[ X , Y ] = - \overline{R}(X, Y) N  =  \langle X, T \rangle Y - \langle Y, T \rangle X.
    \end{equation} 
    where
    \begin{equation}\label{bigT}
        T = C_1 \nu_1 T_1 + C_2 \nu_2 T_2 + C_3 \nu_3 T_3 = 2 \mu_2 \mu_3 \nu_1 T_1 + 2 \mu_3 \mu_1 \nu_2 T_2 + 2 \mu_1 \mu_2 \nu_3 T_3,
    \end{equation}
    
    \item[(iv)]  For all $X \in \mathfrak{X}(\Sigma)$, we have 
    \begin{equation}\label{nabla_Ts}
        \begin{aligned}
            \nabla_X T_1 = & \nu_1 SX + \mu_3\langle X, T_3 \rangle T_2 - \mu_2 \langle X, T_2 \rangle T_3, \\ 
            \nabla_X T_2 = & \nu_2 SX + \mu_1 \langle X, T_1 \rangle T_3 - \mu_3 \langle X, T_3 \rangle T_1, \\
            \nabla_X T_3 = & \nu_3 SX + \mu_2 \langle X, T_2 \rangle T_1 - \mu_1 \langle X, T_1 \rangle T_2,
        \end{aligned}
    \end{equation}
    
    \item[(v)] For the angle functions $\nu_i$, we have  
    \begin{equation}\label{eq_div_nui_unimod}
        \begin{aligned}
            \nabla \nu_1 = & - S T_1 + \mu_3 \nu_2 T_3 - \mu_2 \nu_3 T_2, \\ 
            \nabla \nu_2 = & - S T_2 + \mu_1 \nu_3 T_1 - \mu_3 \nu_1 T_3, \\
            \nabla \nu_3 = & - S T_3 + \mu_2 \nu_1 T_2 - \mu_1 \nu_2 T_1.
        \end{aligned}
    \end{equation}
    
\end{enumerate}
\end{proposition}

\subsection{Non-unimodular metric Lie groups}

Let $\g{g}$ be a non-unimodular $3$-dimensional Lie algebra of the group $G$. Then it can be defined as a semi-direct product $\g{g}=\R^2\rtimes\R$ and, up to rescaling the metric, there exists an orthonormal basis $\{E_1,E_2,E_3\}$ of $\g{g}$ such that $\R^2=\operatorname{span}\{E_1,E_2\}$, and $\ad_{E_3}$ is given by the matrix
\[ A = \begin{bmatrix}
	(1+\alpha) & -(1-\alpha)\beta\\
	(1+\alpha)\beta & (1-\alpha)
\end{bmatrix} , \]
in the basis $\{E_1,E_2\}$, for some constants $\alpha,\beta\geq 0$.
That is, the Lie bracket of $\g{g}$ is given by
\begin{equation}\label{brackets nonunimodular}
\begin{array}{l}
    \big[E_1,E_2\big] = 0, \\
    \big[E_2,E_3\big] = (1-\alpha)\beta E_1+(\alpha-1)E_2,\\ 
    \big[E_3,E_1\big] = (1+\alpha)E_1+(1+\alpha)\beta E_2.
\end{array}
\end{equation}

If $A\neq \operatorname{Id}$, then its determinant is given by $(1-\alpha^2)(1+\beta^2)$ and it provides a complete isomorphism invariant for the Lie algebra $\g{g}$, that is, if $\det(A)=\det(B)$ and $A\neq\operatorname{Id}\neq B$, then $\R^2\rtimes_{A}\R\cong \R^2\rtimes_{B}\R$ as Lie algebras (although their metrics may differ).

\begin{remark} 
It is worth to distinguishing the following three cases:
\begin{enumerate}
        \item If $\alpha=0$, then $G$ is isometric to $\H^3(-1)$. 
        \item If $\alpha=1$, then $G$ is isometric to $\mathbb{E}(-4,\beta )$. We exclude this case since it was already approached in \cite[Theorema~1.1]{MiguelManzano}.
        \item If $\alpha\notin\{0,1\}$ then  $\dim(\Isom(G))=3$.
\end{enumerate}
\end{remark}

A description of the isometry group of $G$ can be found in \cite{Cosgaya}. Using the Koszul formula, we get
\begin{equation}\label{nonunimodularconnection}
	\begin{aligned}
		 \overline{\nabla}_{E_1}E_1 & = (1+\alpha) E_3, & \overline{\nabla}_{E_1}E_2 & = \alpha \beta  E_3, &  \overline{\nabla}_{E_1}E_3 & = -(1+\alpha)E_1-\alpha \beta  E_2,  \\
		 \overline{\nabla}_{E_2}E_1 & = \alpha \beta  E_3, &  \overline{\nabla}_{E_2}E_2 & = (1-\alpha) E_3, &  \overline{\nabla}_{E_2}E_3 & = -\alpha \beta  E_1-(1-\alpha) E_2, \\
		 \overline{\nabla}_{E_3}E_1 & = \beta  E_2, &  \overline{\nabla}_{E_3}E_2 & = - \beta  E_1, &  \overline{\nabla}_{E_3}E_3 & = 0.  
	\end{aligned}
\end{equation}

The following result (cf. \cite{Manzano}) give us the curvature tensor of $G$.

\begin{lemma}
Let $G$ be a tridimensional non-unimodular Lie group. Then, the Riemannian curvature tensor $R$ of $G$ is given by
\begin{equation}\label{eq_R_nonunimod}
        R= D_1 R_1 + D_2 R_2 +  D_3 R_3,
\end{equation}
where $R_i$ is given by 
\begin{eqnarray}\label{eq_Ri_nonunimod}
\begin{aligned}
        R_i(X,Y)Z & = \langle X,Z\rangle Y-\langle Y,Z\rangle X-\langle Z,E_i\rangle\langle X,E_i\rangle Y \\ 
        & \quad + \langle Z,E_i\rangle\langle Y,E_i\rangle X-\langle Y,E_i\rangle\langle X,Z\rangle E_i+\langle X,E_i\rangle\langle Y,Z\rangle E_i.
\end{aligned}
\end{eqnarray}
and 
\[
D_1 = (1-\alpha)^2 (1+\beta^2) - \beta^2, \quad  D_2 = (1+\alpha)^2 (1+\beta^2) - \beta^2, \quad  D_3 = (1-\alpha^2) (1+\beta^2)-\beta^2.
\]
\end{lemma}

The following result is the analogue of Proposition \ref{prop:3.2}.

\begin{proposition}
Let $\Sigma$ be an orientable Riemannian surface isometrically immersed in a non-unimodular metric Lie group $G$. Hence, the tuple $(S, T_1, T_2, T_3, \nu_1, \nu_2, \nu_3)$ satisfies 
\begin{enumerate}
    \item[(i)] Algebraic relations:  
    $$\langle T_i , T_j \rangle =  \delta_{ji} - \nu_i \nu_j, \textnormal{ for all }  i, j \in \{ 1, 2, 3 \}.$$
    \item[(ii)] The Gauss equation is given by 
    $$ \langle R(e_1, e_2) e_2, e_1\rangle = \det(S) - (D_1 \nu_1^2 + D_2 \nu_2^2 + D_3 \nu_3^2),$$
    \item[(iii)]  The Codazzi equation reads 
    \begin{equation}\label{codazzi_nonunimod}
        - \overline{R}(X, Y )N  = \nabla_X S Y - \nabla_Y S X - S[X, Y ] =  \langle X, T \rangle Y - \langle Y, T \rangle X ,
    \end{equation}
    where 
    \begin{equation}\label{bigT_nonunimod}
        T =  D_1 \nu_1 T_1 + D_2 \nu_2 T_2 + D_3 \nu_3 T_3, 
    \end{equation}

    \item[(iv)] For all $X \in \mathfrak{X}(\Sigma)$ we have: 
    \begin{equation}\label{nabla_Ts_nonunimod}
        \begin{aligned}
            \nabla_X T_1 & =  \nu_1 S X +  \left[(1+ \alpha) \langle X , E_1 \rangle  + \alpha\beta \langle X, E_2 \rangle   \right] T_3 + \beta \langle X, E_3 \rangle  T_2 \\
            \nabla_X T_2 & = \nu_2 S X + \left[ \alpha \beta \langle X , E_1 \rangle  +  (1 - \alpha) \langle X, E_2 \rangle  \right] T_3 - \beta  \langle X, E_3 \rangle T_1 \\
            \nabla_X T_3 & = \nu_3 S X  - \left[ (1- \alpha)  \langle X , E_1 \rangle  +  \alpha\beta \langle X, E_2 \rangle  \right] T_1   - \left[ \alpha \beta \langle X , E_1 \rangle +  (1- \alpha) \langle X, E_2 \rangle \right]  T_2 
        \end{aligned}
    \end{equation}
    
    \item[(v)] For the angle functions $\nu_i$ we have:
    \begin{equation}
        \begin{aligned}\label{eq_div_nui_nonunimod}
            \nabla \nu_1 & = - ST_1 + (1+ \alpha) \nu_3 T_1 +  \alpha\beta \nu_3 T_2 +  \beta \nu_2 T_3  \\
            \nabla \nu_2  & = -  ST_2 + \alpha \beta \nu_3 T_1 +  (1 - \alpha) \nu_3 T_2 -  \beta \nu_1 T_3  \\
             \nabla \nu_3 & = - ST_3 - [(1- \alpha) \nu_1 +   \alpha \beta \nu_2 ] T_1 - [\alpha\beta \nu_1 +  (1- \alpha)   \nu_2] T_2 
        \end{aligned}
    \end{equation}
\end{enumerate}
\end{proposition}
\begin{proof} 
Item (i) follows directly from the definition of $T_i$. To prove (ii), we consider the extrinsic and the mean curvature of the immersion given by
\[
K_{\textnormal{ext}} = \langle S e_1, e_1 \rangle \langle S e_2, e_2 \rangle - \langle S e_1, e_2 \rangle^2
\quad \textnormal{and} \quad
H = \langle S e_1, e_1 \rangle + \langle S e_2, e_2 \rangle.
\]
The Gauss curvature is the intrinsic sectional curvature of the tangent plane, given by $\langle R(e_1, e_2)e_2, e_1\rangle$, where $R$ is the Riemann curvature tensor of the surface $\Sigma$. Equation \eqref{eq_Ri_nonunimod} gives 
\[
R_i( e_1 , e_2 ) e_1 =  e_2 - \langle e_1 , E_i \rangle \langle e_1 , E_i \rangle e_2  + \langle e_1 , E_i \rangle \langle e_2 , E_i \rangle e_1 - \langle e_2 , E_i \rangle E_i,
\]
which implies
\[\langle R_i( e_1 , e_2 ) e_1 , e_2 \rangle =  1 - \langle e_1 , E_i \rangle^2 - \langle e_2 , E_i \rangle^2.
\]
Since $e_1, e_2 \in T\Sigma$, then $\langle e_i , E_i \rangle = \langle e_i, T_i \rangle $. Hence
\[
\langle R_i( e_1 , e_2 ) e_1 , e_2 \rangle =  1 - \langle \langle e_1 , T_i \rangle e_1   - \langle e_2 , T_i \rangle e_2  , T_i \rangle  = 1 - \langle T_i, T_i \rangle = \nu_i^2,
\]
and the Gauss equation reads
\[
\langle R(e_1, e_2)e_2, e_1 \rangle = \langle \overline{R}(e_1, e_2) e_2, e_1 \rangle + \det(S) = \det(S) - (D_1 \nu_1^2 + D_2 \nu_2^2 + D_3 \nu_3^2 ).
\]
A similar computation as above gives the Codazzi equation
\[
\nabla_X S Y - \nabla_Y S X - S[X, Y] = - \overline{R}(X, Y )N = \langle X, T \rangle Y - \langle Y, T \rangle X,
\]
where $ T = D_1 \nu_1 D_1 + D_2 \nu_2 T_2 + D_3 \nu_3 T_3$, 
giving item (iii). To prove (iv) and (v), we will write $\overline{\nabla}_X E_i$ in two different ways. On the one hand, we have 
\begin{equation}\label{eq_VE_i_1}
    \overline{\nabla}_X E_i = \overline{\nabla}_X(T_i + \nu_i N) = (\nabla_X T_i - \nu_i SX ) + \left(\langle S T_i, X \rangle + \langle \nabla \nu_i, X\rangle \right) N.
\end{equation}
On the other hand, 
\begin{equation}\label{eq_proof_prop_conecEi_nonunimod}
    \overline{\nabla}_X E_i = \sum_{j=1}^3  \langle X, E_j \rangle \overline{\nabla}_{E_j} E_i .
\end{equation}
Computing \eqref{eq_proof_prop_conecEi_nonunimod} for each case and decomposing $\overline{\nabla}_X E_i$ as 
\[
\overline{\nabla}_X E_i = (\overline{\nabla}_X E_i)^\top + (\overline{\nabla}_X E_i)^\perp,
\]
yields
    \begin{equation}\label{eq_VE_i_2}
        \begin{aligned}
            (\overline{\nabla}_X E_1)^\top & = \left[ \langle X , E_1 \rangle (1+ \alpha) +  \langle X, E_2 \rangle \alpha\beta  \right] T_3 +  \langle X, E_3 \rangle \beta T_2 ,\\
            (\overline{\nabla}_X E_2)^\top & = \left[\langle X , E_1 \rangle \alpha \beta +  \langle X, E_2 \rangle (1 - \alpha) \right] T_3 -  \langle X, E_3 \rangle \beta T_1, \\
            (\overline{\nabla}_X E_3)^\top & =  - \left[ \langle X , E_1 \rangle (1- \alpha)  +  \langle X, E_2 \rangle  \alpha\beta\right] T_1   - \left[ \langle X , E_1 \rangle  \alpha \beta + \langle X, E_2 \rangle  (1- \alpha) \right]  T_2, \\
            (\overline{\nabla}_X E_1 )^\perp & = \left( \left[ \langle X , E_1 \rangle (1+ \alpha) +  \langle X, E_2 \rangle \alpha\beta  \right] \nu_3 +  \langle X, E_3 \rangle \beta \nu_2 \right) N,  \\
            (\overline{\nabla}_X E_2)^\perp & = \left(\left[\langle X , E_1 \rangle \alpha \beta +  \langle X, E_2 \rangle (1 - \alpha) \right]\nu_3 -  \langle X, E_3 \rangle \beta \nu_1\right) N, \\
            (\overline{\nabla}_X E_3)^\perp & = -  \left(\left[ \langle X , E_1 \rangle (1- \alpha)  +  \langle X, E_2 \rangle  \alpha\beta\right] \nu_1  + \left[ \langle X , E_1 \rangle  \alpha \beta + \langle X, E_2 \rangle  (1- \alpha) \right]  \nu_2\right) N.
        \end{aligned}
    \end{equation}
Comparing equations \eqref{eq_VE_i_1} and \eqref{eq_VE_i_2}, we obtain  equations \eqref{nabla_Ts_nonunimod} and \eqref{eq_div_nui_nonunimod}.
\end{proof}

\section{Surfaces with constant principal curvatures}
\label{sec_consnt_angle_equiv_const_princ_curvat}

In this section, we characterize surfaces with constant principal curvatures in terms of the constancy of the angle functions. Totally umbilical surfaces in tridimensional metric Lie groups are well known. Indeed, a complete classification for the unimodular case can be found in \cite[Theorem~3.8]{Manzano}, whereas for the non-unimodular case the complete classification is given in \cite[Theorem~4.4]{Manzano}. In particular, when group of isometry of $G$ is tridimensional and the umbilicity function is constant, then in view of \cite{MiguelTarciosTomas}, such surfaces are also homogeneous.

We point out that a cruder description of the curvature of a Riemannian manifold at a point is provided by the Ricci curvature  $\textnormal{Ric}(X)$. More precisely, if we choose an orthonormal basis $\{e_1,\dots,e_n\}$ consisting of eigenvectors, then the Ricci curvature can be diagonalized. In particular, the numbers $\textnormal{Ric}(e_i)$ can be identified with the principal Ricci curvatures, and the collection of signs $\{ \textnormal{sgn } \textnormal{Ric}(e_i)\}_{i=1}^n$ can be identified with the signature of $\textnormal{Ric}$.

In our case, if $\{E_1,E_2,E_3\}$ denotes an orthonormal basis of $G$, it follows from \cite[Theorem~4.3]{Milnor} that such basis diagonalizes the Ricci curvature and the principal Ricci curvatures are given by
\[
\textnormal{Ric}(E_1) = 2 \mu_2 \mu_3, \quad \textnormal{Ric}(E_2) = 2 \mu_1 \mu_3, \quad \textnormal{Ric}(E_3) = 2 \mu_1 \mu_2,
\]
for the unimodular case, while if $G$ is non unimodular, then \cite[Lemma~6.5]{Milnor} states that the  basis $\{E_1,E_2,E_3\}$ also diagonalizes the Ricci curvature and the principal Ricci curvatures are
\[
\textnormal{Ric}(E_1) = 2(1 + \alpha + \alpha\beta^2),  \quad 
\textnormal{Ric}(E_2) = 2(1 - \alpha - \alpha \beta^2), \quad 
\textnormal{Ric}(E_3) = 2(1 + \alpha^2 + \alpha^2 \beta^2).
\]

\begin{theorem}\label{Teo_nonunimod_constantprincipal_equiv_constantangle}
    Let $G$ be a tridimensional metric Lie group, whose isometry group is tridimensional, and  $\Sigma \subset G$ be an regular surface of constant principal curvatures $\eta_1$ and $\eta_2$ such that $\eta_1 \ne \eta_2$. Then it has constant angle functions.
\end{theorem}
\begin{proof}
Let $\{e_1, e_2\}$ be a basis of principal directions along $\Sigma$ satisfying \eqref{eq_def_ort_basis_princ_direc}. Since $\eta_1 \neq \eta_2$ are distinct constants, from Codazzi equations \eqref{Codazzi_equation} and \eqref{Codazzi_equation_CMS}  we have      \begin{equation}\label{eq_proof_const_princ_curv_coddazzi_unimod}
\begin{aligned}
            (\eta_1 - \eta_2 ) \Psi_1 & = 2 \mu_2 \mu_3  b_1 \nu_1 + 2 \mu_1 \mu_3 b_2 \nu_2  + 2 \mu_1 \mu_2  b_3 \nu_3 , \\ 
            - (\eta_1 - \eta_2 ) \Psi_2 & =  2 \mu_2 \mu_3 a_1 \nu_1  + 2 \mu_1 \mu_3 a_2 \nu_2  + 2 \mu_1 \mu_2  a_3 \nu_3 .
\end{aligned}
\end{equation}
Since $e_i(\nu_k) = \langle \nabla \nu_k , e_i \rangle$ and 
\begin{equation} \label{eq:auxTeo4.1}
\overline{\nabla}_{e_i}e_j = \sum_{k=1}^3 e_{i}(c_k) E_k + 
c_k \overline{\nabla}_{e_i} E_k,
\end{equation}
with $c_k = a_k$ or $b_k$ in each case, it follows from equation \eqref{eq_div_nui_unimod} that
    $$\begin{aligned}
        e_1(\nu_1) a_1 + \nu_1 e_1(a_1) & =  \eta_1 (\nu_1^2  - a_1^2) + \Psi_1 \nu_1 b_1  + \mu_3 \nu_2 a_1 a_3 - \mu_2 \nu_3 a_1 a_2 - (\mu_2 - \mu_3) \nu_1 a_2 a_3, \\
        e_1(\nu_2) a_2 + \nu_2 e_1(a_2) & =  \eta_1 (\nu_2^2  - a_2^2) + \Psi_1 \nu_2 b_2  + \mu_1 \nu_3 a_1 a_2 - \mu_3 \nu_1 a_2 a_3 - (\mu_3 - \mu_1) \nu_2 a_1 a_3, \\ 
        e_1(\nu_3) a_3 + \nu_3 e_1(a_3) & =  \eta_1 (\nu_3^2  - a_3^2) + \Psi_1 \nu_3 b_3  + \mu_2 \nu_1 a_2 a_3 - \mu_1 \nu_2 a_1 a_3 - (\mu_1 - \mu_2) \nu_3 a_1 a_2, \\
        e_2(\nu_1) b_1 + \nu_1 e_2(b_1) & =  \eta_2 (\nu_1^2  - b_1^2) + \Psi_2 \nu_1 a_1  + \mu_3 \nu_2 b_1 b_3 - \mu_2 \nu_3 b_1 b_2 - (\mu_2 - \mu_3) \nu_1 b_2 b_3, \\
        e_2(\nu_2) b_2 + \nu_2 e_2(b_2) & =  \eta_2 (\nu_2^2  - b_2^2) + \Psi_2 \nu_2 a_2  + \mu_1 \nu_3 b_1 b_2 - \mu_3 \nu_1 b_2 b_3 - (\mu_3 - \mu_1) \nu_2 b_1 b_3, \\
        e_2(\nu_3) b_3 + \nu_3 e_2(b_3) & =  \eta_2 (\nu_3^2  - b_3^2) + \Psi_2 \nu_3 a_3  + \mu_2 \nu_1 b_2 b_3 - \mu_1 \nu_2 b_1 b_3 - (\mu_1 - \mu_2) \nu_3 b_1 b_2.  
    \end{aligned} $$
    For the non unimodular case and when $\eta_1 \neq \eta_2$ are constant, from Codazzi equations \eqref{Codazzi_equation} and \eqref{codazzi_nonunimod} we have  \begin{equation}\label{eq_proof_const_princ_curv_coddazzi_nonunimod}
    \begin{aligned}
        - \Psi_1 (\eta_1 - \eta_2) = & (1+\beta^2) \left[(1-\alpha)^2 \nu_1 b_1 + (1+\alpha)^2 \nu_2 b_2 + (1-\alpha^2) \nu_3 b_3 \right] \\
        \Psi_2  (\eta_1 - \eta_2) = & (1+\beta^2) \left[(1-\alpha)^2  \nu_1 a_1 + (1+\alpha)^2 \nu_2 a_2 + (1-\alpha^2) \nu_3 a_3 \right] 
    \end{aligned}
    \end{equation}
    Since $e_i(\nu_k) = \langle \nabla \nu_k , e_i \rangle$, by equation \eqref{eq_div_nui_nonunimod} we obtain
        $$ \begin{aligned}
            e_1(\nu_1) & = - \eta_1 a_1 + (1+ \alpha) \nu_3 a_1 +  \alpha\beta \nu_3 a_2 +  \beta \nu_2 a_3, \\
            e_1(\nu_2) & = - \eta_1 a_2 + \alpha \beta \nu_3 a_1 +  (1 - \alpha) \nu_3 a_2 -  \beta \nu_1 a_3 ,  \\
            e_1(\nu_3) & = - \eta_1 a_3 - [(1- \alpha) \nu_1 +   \alpha \beta \nu_2 ] a_1 - [\alpha\beta \nu_1 +  (1- \alpha)   \nu_2] a_2 , \\ 
            e_2(\nu_1) & = - \eta_2 b_1 + (1+ \alpha) \nu_3 b_1 +  \alpha\beta \nu_3 b_2 +  \beta \nu_2 b_3 , \\ 
            e_2(\nu_2) & = - \eta_2 b_2 + \alpha \beta \nu_3 b_1 +  (1 - \alpha) \nu_3 b_2 -  \beta \nu_1 b_3 ,  \\ 
            e_2(\nu_3) & = - \eta_2 b_3 - [(1- \alpha) \nu_1 +   \alpha \beta \nu_2 ] b_1 - [\alpha\beta \nu_1 +  (1- \alpha)   \nu_2] b_2 .  
        \end{aligned} $$
    Again, from \eqref{eq:auxTeo4.1}, we have
        $$\begin{aligned} 
            e_1(a_1) & = \Psi_1 b_1 - \eta_1 \nu_1 + a_2 a_3 \beta + a_3[a_1(1+\alpha) + a_2\alpha\beta] \\ 
            e_1(a_2) & = \Psi_1 b_2 - \eta_1 \nu_2 - a_1 a_3 \beta + a_3[a_1\alpha\beta + a_2(1-\alpha)] \\ 
            e_1(a_3) & = \Psi_1 b_3 - \eta_1 \nu_3 - a_1^2(1+\alpha) - 2a_1 a_2 \alpha\beta - a_2^2(1-\alpha) \\
            e_1(b_1) & = -\Psi_1 a_1 + a_2 a_3 \beta + a_3[a_1(1+\alpha) + a_2\alpha\beta] \\ 
            e_1(b_2) & = -\Psi_1 a_2 - a_1 a_3 \beta + a_3[a_1\alpha\beta + a_2(1-\alpha)] \\ 
            e_1(b_3) & = -\Psi_1 a_3 - a_1^2(1+\alpha) - 2a_1 a_2 \alpha\beta - a_2^2(1-\alpha), \\
            e_2(a_1) & = \Psi_2 b_1 + a_2 b_3 \beta + a_3[b_1(1+\alpha) + b_2\alpha\beta] \\ 
            e_2(a_2) & = \Psi_2 b_2 - a_1 b_3 \beta + a_3[b_1\alpha\beta + b_2(1-\alpha)] \\ 
            e_2(a_3) & = \Psi_2 b_3 - a_1[b_1(1+\alpha) + b_2\alpha\beta] - a_2[b_1\alpha\beta + b_2(1-\alpha)] \\
            e_2(b_1) & = -\Psi_2 a_1 - \eta_2 \nu_1 + b_2 b_3 \beta + b_3[b_1(1+\alpha) + b_2\alpha\beta] \\ 
            e_2(b_2) & = -\Psi_2 a_2 - \eta_2 \nu_2 - b_1 b_3 \beta + b_3[b_1\alpha\beta + b_2(1-\alpha)] \\ 
            e_2(b_3) & = -\Psi_2 a_3 - \eta_2 \nu_3 - b_1^2(1+\alpha) - 2b_1 b_2 \alpha\beta - b_2^2(1-\alpha) 
        \end{aligned}$$
    Now, in view of equations  \eqref{eq_proof_const_princ_curv_coddazzi_unimod} and \eqref{eq_proof_const_princ_curv_coddazzi_nonunimod}, we get 
    \begin{equation}\label{eq_proof_const_princ_curv_e(Psii)_unimod}
            e_1(\Psi_2) = \sum_{i=1}^3 \frac{\textnormal{Ric}(E_i)}{\eta_2 - \eta_1}  \left( e_1(\nu_i) a_i + \nu_i e_1(a_i) \right), \quad  
            e_2(\Psi_1) =  \sum_{i=1}^3 \frac{\textnormal{Ric}(E_i)}{\eta_1 - \eta_2} \left( e_2(\nu_i) b_i + \nu_i e_2(b_i) \right).
    \end{equation}
    Hence, $e_1(\Psi_2)$ and $e_2(\Psi_1)$ are polynomials in the variables $a_i, b_i, \nu_i$. Now the Gaussian curvature of $\Sigma$ is given by 
        $$ \langle R(e_1 , e_2) e_1  , e_2 \rangle = e_1(\Psi_2)  -  e_2(\Psi_1) - \Psi_1^2 - \Psi_2^2 . $$
    Thus Gauss equation, for the unimodular and non unimodular cases respectively, becomes 
        \begin{equation}\label{eq_proof_const_princi_curvat_polynom}
            \begin{aligned}
                e_2(\Psi_1) - e_1(\Psi_2) - \Psi_1^2 - \Psi_2^2  & = \eta_1 \eta_2 - C_1 \nu_2^2 - C_2 \nu_2^2 - C_3 \nu_3^2, \\ 
                e_2(\Psi_1) - e_1(\Psi_2) - \Psi_1^2 - \Psi_2^2  & = \eta_1 \eta_2 - D_1 \nu_2^2 - D_2 \nu_2^2 - D_3 \nu_3^2. 
            \end{aligned}
        \end{equation}
    Replacing equations \eqref{eq_proof_const_princ_curv_coddazzi_unimod}, \eqref{eq_proof_const_princ_curv_coddazzi_nonunimod} and  \eqref{eq_proof_const_princ_curv_e(Psii)_unimod} in equation \eqref{eq_proof_const_princi_curvat_polynom}, for each case separately and respectively,  and since $\eta_1$ and $\eta_2$ are constant, we obtain purely algebraic polynomials on the components $(a_i, b_i, \nu_i)$. In both cases, these $9$ variables form an orthonormal matrix $SO(3)$ mapping the local frame $\{e_1, e_2, N\}$ to $\{E_1, E_2, E_3\}$. If we assume they share the same orientation, this matrix lives in the special orthogonal group $SO(3)$, which is a three-dimensional manifold. Therefore it resumes to only $3$ independent variables that we choose to be angle functions, for the sake of convenience. 
    In fact, by Remark \ref{remark_muis} we have $\mu_1 \ne 0$ and $\mu_3 \ne 0$. If $\mu_2 = 0 $, Codazzi equations \eqref{eq_proof_const_princ_curv_coddazzi_unimod} and the polynomial \eqref{eq_proof_const_princi_curvat_polynom} simplify, but not degenerate. If $\mu_2 \ne 0$, the ambient Ricci eigenvalues $\text{Ric}(E_1)$, $\text{Ric}(E_2)$, and $\text{Ric}(E_3)$ are strictly pairwise distinct, thus the polynomial again do not degenerate. 
    Symmetrically, under the hypothesis that $\alpha \notin \{0, 1\}$ and the ambient Ricci eigenvalues are strictly pairwise distinct, the polynomial in the second case also do not degenerate.

    In both cases, the condition that $\{e_1,e_2\}$ forms a basis of principal directions, together with the polynomials arising from the Codazzi equations (\eqref{eq_proof_const_princ_curv_coddazzi_unimod} or \eqref{eq_proof_const_princ_curv_coddazzi_nonunimod}, respectively) and the polynomial \eqref{eq_proof_const_princi_curvat_polynom} derived from the Gauss equation, yields a non-degenerate system of three polynomials in the three angle functions $\nu_i$. Although three distinct polynomials do not, in general, restrict the solution space to dimension zero, here the assumption that the surface is not totally umbilical, combined with the independent geometric information encoded by the Gauss and Codazzi equations, provides the structure needed to reduce the dimension of the solution space to zero. Consequently, the angle functions $\nu_i$ take values in a discrete set. Finally, since the unit normal Gauss field is continuous, these angle functions must be constant.
\end{proof}

\section{Constant angle functions and homogeneous surfaces} \label{section_constantangle_homogenous}

\emph{Homogeneous surfaces} are those generated by the action of a subgroup of the isometry group of the ambient space, which acts transitively on the surface. The classification of such surfaces in space forms dates back to the early twentieth century, as one can see in \cite{Cartan38, Cartan39, LeviCivita, Segre, Somigliana}. These developments also laid the foundation for the study of surfaces whose parallel surfaces all have constant mean curvature. Such surfaces are known as \emph{isoparametric} surfaces, and the corresponding foliations are called \emph{isoparametric foliations}.

When the ambient space is a tridimensional metric Lie group whose maximal isometry group also has dimension $3$, a complete classification of homogeneous surfaces can be found in \cite{MiguelTarciosTomas}.

\arrayrulecolor{black}

\begin{theorem}
\label{lemma_constantangle_homgogeneous_unimodular}
Let $G$ be a tridimensional unimodular metric Lie group that is neither of constant sectional curvature nor an $\mathbb{E}(\kappa,\tau)$ space. If $\Sigma$ is a surface in $G$ that has constant angle functions, then $\Sigma$ is homogeneous.
\end{theorem}
\begin{proof}
The constancy of the angle functions imply, by \cite[Proposition~3.16.]{CastroManzanoSantiago}, that
\begin{equation}\label{eq_zeta_unimod}
\zeta = \lambda_1 \nu_1^2 + \lambda_2 \nu_2^2 + \lambda_2 \nu_1^2 = 0.
\end{equation}
Equation \eqref{eq_zeta_unimod} together with $\|N\| =1$ gives us the following system
\begin{equation}\label{eq_def_omega_unimod}
\begin{cases}
\begin{aligned}
\nu_1^2 & = \frac{1}{3} + (\lambda_3 - \lambda_2) \omega \\
\nu_2^2 & = \frac{1}{3} + (\lambda_1 - \lambda_3) \omega \\
\nu_3^2 & = \frac{1}{3} +  (\lambda_2 - \lambda_1) \omega 
\end{aligned},
\end{cases}
\end{equation}
for some function $\omega \in C^\infty(\Sigma)$. Also, since the angle functions are constant by hypothesis, one has
\[
\overline{\nabla}_X N  = \nu_1 \overline{\nabla}_X E_1 + \nu_2 \overline{\nabla}_X E_2 + \nu_3 \overline{\nabla}_X E_3,
\]
for all $X\in\mathcal{X}(\Sigma)$. Since $G$ is not of constant sectional curvature and the $\mathbb{E}(\kappa,\tau)$ spaces are also excluded, then we have 3 cases: 
\vspace{.2cm} \\
Case 1: $G=\tilde{\textnormal{E}}_2$. In this case, we have $\lambda_1 > \lambda_2 > 0 = \lambda_3$ and thus $\mu_1=-\mu_2$. Moreover, equation \eqref{eq_zeta_unimod} becomes $ \nu_1^2  \lambda_1 = -  \nu_2^2  \lambda_2$. If $\nu_1 \ne 0$ and $\nu_2 \ne 0$, it follows from \eqref{eq_def_omega_unimod} that
\[
\frac{\lambda_1}{3}  - \lambda_1\lambda_2 \omega = -\frac{\lambda_2}{3} - \lambda_1 \lambda_2  \omega,
\]
which implies $\lambda_1 = -  \lambda_2$. But this happens if and only if $\lambda_1 = \lambda_2 = 0 $, a contradiction. Hence $\nu_1 = \nu_2 = 0 $ and thus $\nu_3 = 1$. Moreover, the principal curvatures for every $p \in \Sigma$ are $\pm \mu_1$, which gives exactly the homogeneous surfaces of $\tilde{\textnormal{E}}_2$ described in \cite{MiguelTarciosTomas}.
\vspace{.2cm} \\
Case 2: $G=\textnormal{Sol}_3$. Then $ \lambda_1 > \lambda_2 = 0 > \lambda_3$ and thus $\mu_3 = - \mu_1$. Moreover equation \eqref{eq_zeta_unimod} becomes $ \nu_1^2  \lambda_1 = -  \nu_3^2  \lambda_3. $
\begin{enumerate}
\item[(a)] If $\nu_1 = 0$, then $\nu_3 = 0$ and thus $\nu_2 = 1$. Since $\{E_1, E_3\}$ forms a orthonormal basis to $T_p \Sigma$ and $N = - E_2$, we have  
$$ \overline{\nabla}_{E_1} N  = - \mu_1 E_3 =  \mu_3 E_3 , \quad \overline{\nabla}_{E_3} N  =  \mu_3 E_1.  $$
Since $ S_p(Y) = - \overline{\nabla}_Y N $, for all $Y \in T_p \Sigma $, we have 
$$ \langle \overline{\nabla}_{E_1} N , E_1 \rangle = \langle \overline{\nabla}_{E_3} N , E_3 \rangle = 0, \quad \langle \overline{\nabla}_{E_1} N , E_3 \rangle = \langle \overline{\nabla}_{E_3} N , E_1 \rangle =  \mu_3. $$
Hence, the principal curvatures for every $p \in \Sigma$ are $\pm \mu_3$, which gives exactly the homogeneous surfaces of $\textnormal{Sol}_3$ described in \cite{MiguelTarciosTomas}. 
\item[(b)] If $\nu_1 \ne 0$ and $\nu_3 \ne 0$ and since 
            $$ V = \dfrac{\nu_3 E_1 - \nu_1 E_3}{\sqrt{\nu_1^2 + \nu_3^2}}, \quad  W = \dfrac{1}{\sqrt{\nu_1^2 + \nu_3^2}} \left[ \nu_1\nu_2 E_1 - (\nu_1^2 + \nu_3^2 ) E_2 + \nu_2\nu_3  E_3 \right] $$
            forms a orthonormal basis to $T_p \Sigma$, we have 
            $$ \overline{\nabla}_V N  = \frac{-\mu_1}{\sqrt{\nu_1^2 + \nu_3^2} } \big[ \nu_1 \nu_2 E_1 + (\nu_3^2 - \nu_1^2 ) E_2 - \nu_2 \nu_3 E_3 \big]. $$
            and 
            $$\overline{\nabla}_W N = \dfrac{ - [\mu_2 (\nu_1^2 + \nu_3^2) - \mu_1 \nu_2^2 ] \nu_3 E_1 - 2 \mu_1 \nu_1 \nu_2 \nu_3  E_2 + [\mu_2(\nu_1^2 + \nu_3^2)  + \mu_1 \nu_2^2] \nu_1 E_3 }{\sqrt{\nu_1^2 + \nu_3^2}} $$
            Thus $\langle \overline{\nabla}_V N , V \rangle  =  -\langle \overline{\nabla}_W N , W \rangle $ and $ \langle \overline{\nabla}_V N , W \rangle = \langle \overline{\nabla}_W N , V \rangle $, where 
            $$ \langle \overline{\nabla}_V N , V \rangle = \dfrac{- 2 \mu_1 \nu_1 \nu_2 \nu_3}{\nu_1^2 + \nu_3^2 }, \quad  \langle \overline{\nabla}_V N , W \rangle = \dfrac{\mu_1 ( \nu_3^2 - \nu_1^2)  }{\nu_1^2 + \nu_3^2},$$
            Now, since $ \nu_3 = \pm \sqrt{- \lambda_1/\lambda_3} \nu_1 $, the principal curvatures for every $p \in \Sigma$ are given by $ \pm \sqrt{(\lambda_1+\lambda_3)^2/4 - \lambda_1 \lambda_3 \nu_2^2}$. Moreover, as $|\nu_2| < 1 $, all the possible shape operators describe exactly the  homogeneous surfaces of $\textnormal{Sol}_3$ classified  in \cite{MiguelTarciosTomas}.
\end{enumerate}
Case 3: 
$G = \widetilde{\textnormal{SL}}_2(\mathbb{R})$. In this case, one has $\lambda_1 > \lambda_2 > 0 > \lambda_3$.  Since
$$ V = \dfrac{\nu_3 E_1 - \nu_1 E_3}{\sqrt{\nu_1^2 + \nu_3^2}}, \qquad  W = \dfrac{1}{\sqrt{\nu_1^2 + \nu_3^2}} \left[ \nu_1\nu_2 E_1 - (\nu_1^2 + \nu_3^2 ) E_2 + \nu_2\nu_3  E_3 \right] 
$$
forms a orthonormal basis to $T_p \Sigma$. We have 
$$ \overline{\nabla}_V N  = \frac{1}{\sqrt{\nu_1^2 + \nu_3^2} } \big[ \mu_3 \nu_1 \nu_2 E_1 - (\mu_3 \nu_1^2 + \mu_1  \nu_3^2) E_2 + \mu_1 \nu_2 \nu_3 E_3 \big]. 
$$
and
$$
\overline{\nabla}_W N = \dfrac{ - [\mu_2 (\nu_1^2 + \nu_3^2) + \mu_3 \nu_2^2 ] \nu_3 E_1 + (\mu_3 - \mu_1) \nu_1 \nu_2 \nu_3  E_2 + [\mu_2(\nu_1^2 + \nu_3^2)  + \mu_1 \nu_2^2] \nu_1 E_3  }{\sqrt{\nu_1^2 + \nu_3^2}}.
$$
Thus
\[
\langle \overline{\nabla}_V N , V \rangle
=-\langle \overline{\nabla}_W N , W \rangle
\quad\text{and}\quad
\langle \overline{\nabla}_V N , W \rangle =
\langle \overline{\nabla}_W N , V \rangle,
\]
where
$$
\langle \overline{\nabla}_V N , V \rangle  
=  -( \mu_1 - \mu_3 )\dfrac{\nu_1 \nu_2 \nu_3}{\nu_1^2 + \nu_3^2 }, 
\quad
\langle \overline{\nabla}_V N , W \rangle = \dfrac{  \mu_3 \nu_1^2 + \mu_1  \nu_3^2  }{\nu_1^2 + \nu_3^2}.
$$
Thus 
$$
S = \frac{1}{\nu_1^2 + \nu_3^2}  
\begin{bmatrix}
\nu_1 \nu_2 \nu_3( \mu_1 - \mu_3 ) &  - (\mu_3 \nu_1^2 + \mu_1 \nu_3^2)  \\ 
- (\mu_3 \nu_1^2 + \mu_1 \nu_3^2)  & - \nu_1 \nu_2 \nu_3 (\mu_1 - \mu_3)
\end{bmatrix}.
$$
Proceeding as as we do to find system \eqref{eq_def_omega_unimod}, one can also find
$$ 
\nu_1^2 = A + (\lambda_3 - \lambda_2) \omega, \quad  \nu_2^2 = B + (\lambda_1 - \lambda_3) \omega, \quad \nu_3^2 = C +  (\lambda_2 - \lambda_1) \omega,
$$
where   
$$
A = \frac{- \lambda_3}{ 2(\lambda_1 - \lambda_3)}, \qquad B = \frac{\lambda_3}{ 2(\lambda_3 - \lambda_2)}, \qquad  C = \frac{\lambda _2 \lambda _3+\lambda _1 \left(\lambda _3-2 \lambda _2\right)}{2 \left(\lambda _1-\lambda _3\right) \left(\lambda _3-\lambda _2\right)}. 
$$
Therefore,
$$
\nu_1 = \sqrt{\frac{(\lambda_3 - \lambda_2) \nu_2^2 - \lambda_3 }{\lambda_1 - \lambda_3}}  , \quad \nu_3 =- \sqrt{ \frac{(\lambda_2 - \lambda_1) \nu_2^2 + \lambda_1 }{\lambda_1 - \lambda_3}} . 
$$
Since $|\nu_2| < 1 $, all the possible shape operators describe exactly the  homogeneous surfaces of $\widetilde{\textnormal{SL}}_2(\mathbb{R})$ classified  in \cite{MiguelTarciosTomas}. 
\end{proof}

We conclude this section by considering the non-unimodular case.

\begin{theorem}
\label{lemma_constantangle_homogeneous_nonunimodular}
Let $\Sigma$ be a surface of a tridimensional non-unimodular metric Lie group $G$. If $\Sigma$ has constant angle functions, then it is homogeneous.
\end{theorem}
\begin{proof}
Supposing we have constant angle functions $\nu_1, \nu_2, \nu_3 \in \R$ and assuming that $\nu_3 \ne 0$, we can consider
\[
Y_1 = \nu_3 E_1 - \nu_1 E_3 
\quad\text{and}\quad
Y_2 = \nu_3 E_2 - \nu_2 E_3,
\]
which form a tangent frame in $\Sigma$ and satisfy
\[
\langle [Y_1, Y_2], N \rangle = \nu_3 \chi
\quad\text{and}\quad
\chi = \nu_1^2(1 - \alpha) \beta + 2 \nu_1\nu_2 +  
\nu_2^2(1 +  \alpha)\beta.
\]
If, on the contrary, we have $\nu_3 = 0$, then defining
\[
Z_1 = \nu_2 E_1 - \nu_1 E_2
\quad\text{and}\quad
Z_2 = E_3,
\]
we obtain 
$$
\langle [Z_1, Z_2], N \rangle  = - \chi. 
$$
In each case, we deduce that the distribution $\Delta=\textnormal{span}\{ Y_1, Y_2 \}$, orthogonal to $N$, is integrable if and only if $\chi = 0$. Moreover, if $\beta \ne 0$ and since $\chi = 0$, then as $\|N\| =1$, we have the system
\begin{equation}\label{eq_cond_omega_nonunimodular}
    \begin{cases}
            \begin{aligned}
            \nu_1^2 & =  \omega, \\
            \nu_2^2 & = C_\pm^2 \omega ,\\
            \nu_3^2 & = 1 - (1 + C_\pm^2) \omega,
            \end{aligned}
    \end{cases}    
\end{equation}
for some function $\omega \in C^\infty(\Sigma)$, where 
\[
C_{\pm} = \frac{ - \alpha \pm \sqrt{4\beta^2( \alpha^2 - 1)  + \alpha^2}}{2 \beta  (\alpha + 1)}.
\]
Moreover, we 
$$
\overline{\nabla}_X N  = \nu_1 \overline{\nabla}_X E_1 + \nu_2 \overline{\nabla}_X E_2 + \nu_3 \overline{\nabla}_X E_3,
$$
for all $X\in\mathcal{X}(\Sigma)$. We will approach each case separately: 
\vspace{.2cm} \\
Case 1: Suppose that $\nu_1 = \nu_2 \equiv 0 $, then $N = E_3$. Hence $\{ E_1, E_2\}$ forms a orthonormal basis for $T_p \Sigma$ for all $p$. Since $\langle \overline{\nabla}_{E_2} N , E_1 \rangle = \langle \overline{\nabla}_{E_1} N , E_2 \rangle $,  we have 
$$  
\langle \overline{\nabla}_{E_1} N , E_1 \rangle  = - (1 + \alpha),
\quad
\langle \overline{\nabla}_{E_2} N , E_1 \rangle = - \alpha\beta,
\quad\text{and}\quad
\langle \overline{\nabla}_{E_2} N , E_2 \rangle = - (1 - \alpha).
$$
Hence, the principal curvatures for every $p \in \Sigma$ are $1 \pm \alpha \sqrt{1 + \beta^2}$, which gives exactly the homogeneous surfaces described in \cite{MiguelTarciosTomas}.
\vspace{.2cm} \\
Case 2: Suppose now that $\nu_1 = 0 $, $\nu_2 \ne 0$ and $\nu_3 \ne 0$. Since $\alpha \ne 1 $ by hypothesis and $\chi = 0$, then $\beta = 0$. Since $\{ E_1, V \} $ with $V = \nu_3 E_2 - \nu_2 E_3$ forms a orthonormal basis for $T_p \Sigma$, we have
$$ \overline{\nabla}_{E_1} N = - (1 + \alpha) \nu_3 E_1, \quad \overline{\nabla}_{V} N =  - (1 - \alpha) \nu_3^2 E_2 + (1 - \alpha)\nu_2\nu_3 E_3 $$
Thus $\langle \overline{\nabla}_V N , E_1 \rangle = \langle \overline{\nabla}_{E_1} N , V \rangle  =  0 $ and 
$$ \langle \overline{\nabla}_{E_1} N , E_1 \rangle = - \nu_3 (1 + \alpha), \qquad \langle \overline{\nabla}_V N , V \rangle =  - \nu_3 (1 - \alpha)  $$
Hence, the principal curvatures for every $p \in \Sigma$ are $ (1 \pm \alpha) \nu_3 $. Since $|\nu_3| < 1$, we get exactly the homogeneous surfaces described in \cite{MiguelTarciosTomas}. The cases where $\nu_2 = 0$, $\nu_1 \ne 0$ and $\nu_3 \ne0$ is symmetrical and leads to the same result.
\vspace{.2cm} \\
Case 3: Suppose now that $\nu_1 \ne 0$ and  $\nu_2 \ne 0$. Since 
$$
V = \dfrac{\nu_2 E_1 - \nu_1 E_2}{\sqrt{\nu_1^2 + \nu_2^2}}, \qquad  W = \dfrac{\nu_1\nu_3 E_1 + \nu_2 \nu_3 E_2 -  (\nu_1^2 + \nu_2^2 )  E_3}{\sqrt{\nu_1^2 + \nu_2^2}}
$$
forms a orthonormal basis to $T_p \Sigma$, have 
$$
\begin{aligned} 
        \overline{\nabla}_V N & = \frac{[\alpha \beta \nu_1 - (1 + \alpha) \nu_2] (\nu_3 E_1 - \nu_1 E_3) + [(1 - \alpha)\nu_1 - \alpha \beta \nu_2] (\nu_3 E_2 - \nu_2 E_3)}{\sqrt{\nu_1^2 + \nu_2^2 }}  \\
        \overline{\nabla}_W N & = \dfrac{1 }{\sqrt{\nu_1^2 + \nu_2^2}} \big\{  [ \beta (\nu_1^2 + \nu_2^2)  \nu_2  - (1 + \alpha) \nu_1 \nu_3^2  -  \alpha \beta \nu_2 \nu_3^2 ] E_1 \\ 
        & \qquad \qquad \qquad - [ \beta (\nu_1^2 + \nu_2^2) \nu_1 + \alpha \beta \nu_1 \nu_3^2 + (1 - \alpha) \nu_2 \nu_3^2 ]   E_2 \\ 
        & \qquad \qquad \qquad + [ (1 + \alpha) \nu_1^2  + 2 \nu_1 \nu_2 \alpha \beta + (1 - \alpha) \nu_2^2 ] \nu_3 E_3 \big\}.
\end{aligned}
$$
Moreover, since $\langle \overline{\nabla}_W N , V \rangle = \langle \overline{\nabla}_V N , W \rangle $, we have 
$$ 
\begin{aligned}
        \langle \overline{\nabla}_V N , V \rangle & = \frac{ - \nu_3 [ (1 + \alpha) \nu_2^2 - 2 \alpha \beta \nu_1 \nu_2  + (1 - \alpha)\nu_1^2 ]  }{\nu_1^2 + \nu_2^2 } \\  
        \langle \overline{\nabla}_W N , W \rangle & =  \dfrac{ - \nu_3 [ (1 + \alpha) \nu_1^2  + 2 \alpha \beta \nu_1 \nu_2  + (1 - \alpha) \nu_2^2 ] }{\nu_1^2 + \nu_2^2} \\ 
        \langle \overline{\nabla}_W N , V \rangle &  = \frac{ \alpha\beta(\nu_1^2 - \nu_2^1) - 2 \alpha \nu_1\nu_2  }{\nu_1^2 + \nu_2^2}.
\end{aligned}
$$
Now, let $A_\pm = \pm \sqrt{ \alpha^2 (1 - \beta^2) - \beta^2} $. By equation \eqref{eq_cond_omega_nonunimodular} we have $\nu_2 = C_{\pm} \nu_1 $. Also  
$$
\begin{aligned}
        (1 + \alpha) C_\pm^2 - 2 C_\pm \alpha \beta + (1 - \alpha) & = (1 - A_\pm) (1 + C_\pm^2) \\
         (1 + \alpha) + 2 C_\pm \alpha \beta + (1 - \alpha) C_\pm^2 & =  (1 + A_\pm) (1 + C_\pm^2) \\
         \alpha \beta ( 1 - C_\pm^2) - 2 \alpha C_\pm  & =  - \beta (C_\pm^2 + 1 ) 
\end{aligned}
$$
Hence, the principal curvatures for every $p \in \Sigma$ are $  \nu_3  \pm \sqrt{\nu_3^2 A_\pm^2+ \beta^2}$. Since $|\nu_3| < 1$, we get exactly the homogeneous surfaces described in \cite{MiguelTarciosTomas}.
\end{proof}

\section*{Declaration of AI Usage}

The authors declare that no generative artificial intelligence tools or large language models were used in the writing, editing, proof-reading, or preparation of this manuscript, nor in any aspect of the research, computations, or mathematical proofs presented herein.

\section*{Acknowledgements}

The first author is supported by the FAPESP, grant 2025/28626-8. The second author is supported by FAPESP, grant 2022/16097-2 and grant 2024/00923-6. The third author was supported by FAPDF - Fundação de Apoio a Pesquisa do Distrito Federal, grant 00193-00001678/2024-39, and CNPq, grant 315614/2021-8.

\bibliographystyle{plain}
\bibliography{references}

\end{document}